\documentclass[12pt]{article}
\usepackage{amsmath,amsthm,amssymb, amstext, amsopn, amsxtra}
\usepackage{latexsym}
\usepackage{amsfonts}
\usepackage{xcolor}
\theoremstyle{plain}
\begin{document}
	\begin{center}
	\Large{\bf Unit-central rings with stable range one}

\bigskip
\large{Dinesh Khurana and Shubham Mittal\footnote{The work of the second author is supported by a UGC grant and will form a part of his Ph.D. dissertation under the supervision of the first author.\\[1mm]{\bf 	Mathematics Subject Classification (2020)}. Primary 16U60, 16U70; Secondary
		19B10.\\[1mm]
	}}

\end{center}

\smallskip
	\begin{abstract}
\noindent We construct an example of a non-commutative unit-central ring  with stable range one. This settles a 2010 question	 \cite[Question 3.4]{KMS} of Khurana, Marks and Srivastava and also a 1958 conjecture \cite[p. 714]{M} of Herstein.  
			\end{abstract}

    \section{Introduction}
A ring whose all units are contained in the center is called a {\em unit-central} ring. A ring $R$ is said to have stable range one if for any $a,\,b \in R$ with $aR + bR = R$ there exists $c \in R$ such that $a + bc \in \rm{U}(R)$. In other words, a ring $R$ has stable range one if its every right unimodular row $(a, b)$ is reducible. The definition is left-right symmetric and we refer the reader to \cite{KL} to know more about rings and elements with stable range one. In  \cite[Theorem 2.3]{KMS} it was proved that a unit-central semiexchange ring is commutative.   In  \cite[Question 3.4]{KMS}  the authors asked whether a unit-central ring with stable range one is commutative. As a factor ring of a ring with stable range one also has stable range one and units lift modulo every ideal in a ring with stable range one, it follows that if  a ring is unit-central with stable range one, then so is its every homomorphic image. In \cite[Theorem 4.1]{CLM} question  \cite[Question 3.4]{KMS} was answered positively for a unit-central ring $R$ with stable range one  under any of the following four extra conditions: (i) $R$ is semiprime, (ii) $R$ is left or right Noetherian, (iii) $R$ has unit $1$-stable range, (iv) prime ideals of $R$ are maximal.  But the question  \cite[Question 3.4]{KMS} remains open. 

\bigskip
In \cite{H} Herstein proved that a ring $R$ is commutative if for every $a \in R$ there exists a polynomial $p_a(x) \in \mathbb{Z}[x]$ such that $a - a^2p_a(a) \in \rm{Z}(R)$. Apparently motivated by this result of Herstein,
Utumi in \cite{U} defined a ring $R$ to be a {\em $\xi$}-ring if for any $x \in R$ there exists an element $c \in R$ such that $x^2c-x$ is central. In 1958 Herstein conjectured (see  \cite[p. 714]{M})  that every {\em $\xi$}-ring is a subdirect sum of rings $R_{\alpha}$ such that either (1) $R_{\alpha}$ is a division ring or (2) there exists a central ideal $P_{\alpha}$ of $R_{\alpha}$ such that either $P_{\alpha}=R_{\alpha}$ or $R_{\alpha}/P_{\alpha}$ is a field.
 In \cite{M}, Herstein's conjecture was answered positively under any of the following additional assumptions: (i) $R$ is an algebraic {\em $\xi$}-algebra, (ii) $c$ is contained in the subring generated by $x$ and the center. A weaker version of this conjecture was also proved, where (2) is replaced by the weaker condition; (2$^{\prime}$) Every commutator of $R_{\alpha}$ is in the center. But in its generality, Herstein's conjecture remains open. 

\bigskip    
It is easy to see that a unit-central ring $R$ with stable range one is a $\xi$-ring. Indeed, if $R$ has stable range one, then for an element $x \in R$ there exists an element $c\in R$ such that $x^2c+1-x$ is a unit. Now since units are central,  $x^2c-x$ is also central. The following result shows that \cite[Question 3.4]{KMS} and Herstein's conjecture are related. \\[4mm]

{\noindent \bf Proposition 1.1}. {\em
     If Herstein's conjecture is true, then any unit-central ring with stable range one is commutative. }  \\[3mm]
 {\bf Proof.}
     Let $R$ be a unit-central ring with stable range one. As $R$ is a $\xi$-ring, so if Herstein's conjecture holds then $R$ is subdirect sum of rings $R_{\alpha}$ such that either (1) $R_{\alpha}$ is a division ring or (2) there exists a central ideal $P_{\alpha}$ of $R_{\alpha}$ such that either $P_{\alpha}=R_{\alpha}$ or $R_{\alpha}/P_{\alpha}$ is a field. Being a homomorphic image of $R$ each  $R_{\alpha}$ is also a unit-central ring with stable range one. If $R_{\alpha}$ is a division ring, it is commutative. If there exists a central ideal $P_{\alpha}$ of $R_{\alpha}$ such that  $P_{\alpha}=R_{\alpha}$, then also $R_{\alpha}$ is commutative. Lastly suppose there exists a central ideal $P_{\alpha}$ of $R_{\alpha}$ such that $R_{\alpha}/P_{\alpha}$ is a field.  For any $x \in R_{\alpha}$ if $x \in P_{\alpha}$, then $x  \in \rm{Z}(R_{\alpha})$  as $P_{\alpha}$ is central. If $x \notin P_{\alpha}$, then $x$ is a unit modulo $P_{\alpha}$. As $R_{\alpha}$ has stable range one, $x$ lifts to an unit in $R$. That is there exists a unit $u$  in $R_{\alpha}$ such that $x - u \in P_{\alpha} \subseteq  \rm{Z}(R_{\alpha})$.   As units of $R_{\alpha}$ are central,  $x \in   \rm{Z}(R_{\alpha})$. So in this case also $R_{\alpha}$ is commutative. Thus being a subdirect sum of commutative rings $R$ is also commutative.  \qed

\bigskip
Therefore, the existence of a  non-commutative unit-central ring with stable range one would settle both \cite[Question 3.4]{KMS} and Herstein's conjecture  \cite[p. 714]{M}  in negative. We will construct such a ring in this paper. 
 
 \section{\large Non-commutative unit-central ring with stable range one}
 
 In this section we will construct a non-commutative unit-central ring of stable range one. Our construction is motivated by Nagata rings (see \cite[p. 332]{L}) whose construction involves the localization of a polynomial ring $R[X]$, $R$ a UFD,  at the multiplicative set of all primitive polynomials. We will embed a UFD $R$ into another UFD $R_1$ such that $R_1$ has barely enough units such that every unimodular row of $R$ is reducible in $R_1$. Iterating this process will lead to \lq\lq minimal\rq\rq UFD with stable range one with $R$ as its subring. 
 
\bigskip
The following result is well known. We include a proof for the sake of completeness.

\bigskip
{\noindent \bf Lemma 2.1}. {\em Let $R_1 \subseteq R_2 \subseteq \ldots$ be a countable chain of UFDs and $R=\cup_{i=1}^{\infty}R_i$. Then every irreducible element $p$ of $R$ is prime in $R$. Moreover, if every irreducible element of $R_i$ is irreducible in $R_{i+1}$, then $R=\cup_{i=1}^{\infty}R_i$ is also a UFD.
}    \\[3mm]
{\bf Proof.}
Suppose $p \mid ab$ in $R$. Then $p \mid ab$ in some $R_i$. As $p$ is a nonzero and nonunit in $R_i$ also, so $p=p_1p_2...p_n$ where each $p_i$ is irreducible in $R_i$. As $p$ is irreducible in $R$, only one of these $p_i$, say $p_k$ is a nonunit in $R$. Thus $p$ and $p_k$ are associates in $R$. As $p_k \mid p \mid ab$ in $R_i$ and $p_k$ is irreducible in $R_i$, so either $p_k \mid a$ or $p_k \mid b$ in $R_i$ so in $R$ also. But as $p$ and $p_k$ are associates in $R$, so either $p \mid a$ or $p \mid b$ in $R$ implying that $p$ is prime in $R$.

\medskip
Now assume that every irreducible element of $R_i$ is irreducible in $R_{i+1}$ for every $i$. As every irreducible element of $R$ is prime, in order to show that $R$ is a UFD we only have to show that every nonzero nonunit $a \in R$ can be written as a finite product of irreducibles in $R$. For this  it is enough to show that every irreducible element $p$ in any $R_i$ is irreducible in $R$ also. Let $p \in R_i$ be irreducible and let $p=ab$ in $R$. Then there exists $j$ such that $p,a,b \in R_j$. If $j \leq i$, then $p,a,b \in R_i$ and as $p$ is irreducible in $R_i$, so either $a$ or $b$ is a unit in $R_i$ and thus in $R$ also. Now suppose $j \geq i$. As irreducibles of $R_i$ are irreducibles in $R_{i+1}$ also, so $p$ is irreducible in $R_j$ as well. Thus either $a$ or $b$ is a unit in $R_j$ and hence in $R$.  \qed

\bigskip
{\noindent \bf Construction 2.2}. Let $R$ be a UFD. For any unimodular row $(a,b)\in R^2$ such that $a+br$ is not a unit for every $r\in R$ (this implies $b\neq 0$), we introduce a variable $x_{(a,b)}$ and consider the polynomial ring $R[x_{(a,b)}]$  which is again a UFD. Let $S$ be the multiplicative set of $R[x_{(a,b)}]$ generated by all the units of $R$ and irreducible polynomials $a+bx_{(a,b)}$. Note that $S$ is a saturated multiplicative set and therefore $\frac{f}{s}\in S^{-1}R[x_{(a,b)}]$ is a unit if and only if $f\in S$. Thus, $\rm{U}(S^{-1}R[x_{(a,b)}])$ is generated by the units of $R$ and $u_{(a,b)}=a+bx_{(a,b)}$. If $F$ is the field of quotients of $R$, then as $x_{(a,b)}$ are algebraically independent over $F$ and as $b\neq 0$ in $u_{(a,b)}=a+bx_{(a,b)}$, so $u_{(a,b)}$'s are also algebraically independent over $F$. So it is clear that the field of quotients of $S^{-1}R[x_{(a,b)}]$ is $F(x_{(a,b)})=F(u_{(a,b)})$. Let us call $S^{-1}R[x_{(a,b)}]$ as $R_1$. 

\medskip
 We show that any irreducible element $p$ in $R$ stays irreducible in $R_1$ also. Suppose $p = \frac{f_1}{s_1} \frac{f_2}{s_2} $ where $f_1,\,f_2 \in R[x_{(a,b)}]$ and $s_1,\,s_2 \in S$. Then $ps_1s_2 = f_1f_2$ in $R[x_{(a,b)}]$. As $p$ is also irreducible in the UFD $R[x_{(a,b)}]$, so either $p\mid f_1$ or $p \mid f_2$. Suppose $p \mid f_1$ and $f_1 = pf_3$. Then $ps_1s_2=pf_3f_2$ implying that $f_3f_2 = s_1s_2 \in S$. As $S$ is saturated, $f_2 \in S$ implying that $\frac{f_2}{s_2}$ is a unit in $R_1$. Similarly if $p \mid f_2$, then $\frac{f_1}{s_1}$ is a unit in $R_1$. Thus $p$ is also irreducible in $R_1$. 

\medskip
As $R_1$ is also a UFD, we repeat the above process on $R_1$ and obtain $R_2$. Note that the field of quotients of $R_2$ is $F(u_{(a,b)})(u_{(\alpha,\beta)})=F(u_{(a,b)},u_{(\alpha,\beta)})$ where $(a,b)$ is unimodular in $R$ with $b\neq 0$ and $(\alpha,\beta)$ is unimodular in $R_1$ with $\beta\neq 0$. As $u_{(\alpha,\beta)}$'s are algebraically independent over $F(u_{(a,b)})$ and $u_{(a,b)}$'s are algebraically independent over $F$, so $u_{(\alpha,\beta)}, u_{(a,b)}$'s are algebraically independent over $F$. 

\medskip
Thus we have a chain of UFDs $$R=R_0\subseteq R_1 \subseteq R_2\subseteq ...$$ such that every unimodular row of length two of $R_i$ is reduced in $R_{i+1}$. The union of all these $R_i$ clearly has stable range one. We denote this ring by $S(R)$ i.e.,   $$S(R) =\bigcup_{i=0}^{\infty} R_i.$$  As every irreducible of $R_i$ stays irreducible in $R_{i+1}$, so $S(R)$ is a UFD by Lemma 2.1. Note that any unit of $S(R)$ is a unit of one of the $R_i$ and is thus generated by units of $R$ and elements $u_{(\alpha, \beta)}$ such that $(\alpha, \beta)$ is unimodular in $R_{j}$ where $\alpha+\beta r$ is not a unit for every $r\in R_{j}$  for $j \in \{0, 1, 2, \ldots, i-1 \}$. Also the field of quotients of $S(R)$ is $$F(u_{(\alpha, \beta)} : (\alpha,\beta) \  \text{is unimodular in $R_i$ and } \alpha + \beta r \ \text{is not a unit in $R_{i}$ for any $r\in R_i$}).$$

{\noindent \bf Corollary 2.3}. {\em 
	Let $F$ be a field, then in the notations of Construction 2.2 the field of quotients of  $S(F[x, y])$ is  $K = F(x,y,u_{(\alpha, \beta)})$ and $x,y,u_{(\alpha, \beta)}$ are algebraically independent over $F$ and the unit group of $S(F[x, y])$ is generated by the nonzero elements of $F$ and all $u_{(\alpha, \beta)}$. In particular, if $\delta_1$ and $\delta_2$ are the partial derivatives on $K$ with respect to $x$ and $y$ respectively, then $\delta_1(u) = 0$ and $\delta_2(u) = 0$ for any unit $u$ in $S(F[x,y])$. } 

\bigskip
We are now ready to give an example of a non-commutative unit-central ring with stable range one,  settling  both \cite[Question 3.4]{KMS} and Herstein's conjecture \cite[p. 714]{M}  in negative. We will tacitly use the fact that for any ring $R$ and any ideal $I \subseteq J(R)$ if $R/I$ has stable range one, then so does $R$. 

\bigskip
{\noindent \bf Theorem 2.4}. {\em 
In the notations of Corollary 2.3, 
    the ring $$T = \left \{ \begin{pmatrix} a & \delta_1(a) & m \\ 0 & a & \delta_2(a) \\ 0 & 0 & a 
\end{pmatrix} : a\in S(F[x, y]), \ m\in K \right \} $$ is non-commutative unit-central with  stable range one. } \\[3mm]
 {\bf Proof.} For $X=\begin{pmatrix} x & 1 & 0 \\ 0 & x & 0 \\ 0 & 0 & x 
\end{pmatrix}$ and $Y=\begin{pmatrix} y & 0 & 0 \\ 0 & y & 1 \\ 0 & 0 & y 
\end{pmatrix}$ in $T$, $$XY= \begin{pmatrix} xy & y & 1 \\ 0 & xy & x \\ 0 & 0 & xy 
\end{pmatrix} \neq \begin{pmatrix} xy & y & 0 \\ 0 & xy & x \\ 0 & 0 & xy 
\end{pmatrix} =YX,$$ implying that $T$ is non-commutative. 

\medskip
It is clear that $A=\begin{pmatrix} a & \delta_1(a) & m \\ 0 & a & \delta_2(a) \\ 0 & 0 & a 
\end{pmatrix}$ is invertible in $T$ if and only if $a$ is invertible in $S(F[x, y])$. In this case, $\delta_1(a)=\delta_2(a)=0$ and for any $B=\begin{pmatrix} b & \delta_1(b) & n \\ 0 & b & \delta_2(b) \\ 0 & 0 & b 
\end{pmatrix} \in T$, $$AB=\begin{pmatrix} ab & a\delta_1(b) & an+bm \\ 0 & ab & a\delta_2(b) \\ 0 & 0 & ab 
\end{pmatrix}=BA,$$ implying that $A \in \rm{Z}(T)$. Thus $T$ is unit-central. 

\bigskip
Lastly, the map $\pi:T \to S(F[x,y])$ defined as $$\pi \begin{pmatrix} a & \delta_1(a) & m \\ 0 & a & \delta_2(a) \\ 0 & 0 & a 
\end{pmatrix} = a $$ is a ring epimorphism and $Ker(\pi) = \left \{ \begin{pmatrix} 0 & 0 & m \\ 0 & 0 & 0 \\ 0 & 0 & 0 
\end{pmatrix} :  m\in K \right \}$ is a nilpotent ideal. As $T/N \cong S(F[x, y])$ has stable range one, so $T$ also has stable range one.  \qed

\bigskip 

\bibliographystyle{plain}

 \bigskip
 \noindent Department of Mathematics \\
 \noindent  Panjab University \\
 \noindent  Chandigarh 160\,014, India\\[2mm]
 {\tt dkhurana@pu.ac.in}\\[1mm]
 {\tt shbm66.sm@gmail.com}
\end{document}